\documentclass[11pt]{article}
\usepackage[mathvars]{brsheader} 
\abbreviateBBMathFont

\title{A note on hypergraph non-jumps}
\author{Benjamin \textsc{Gillott}\footnotemark[1] \and Benedict \textsc{Randall Shaw}\footnotemark[1]}
\date{December 2026}

\begin{document}

\maketitle

\renewcommand{\thefootnote}{\fnsymbol{footnote}}
\footnotetext[1]{\href{mailto:bg449@cam.ac.uk}{bg449@cam.ac.uk} and \href{mailto:bwr26@cam.ac.uk}{bwr26@cam.ac.uk} respectively, Department of Pure Mathematics and Mathematical Statistics (DPMMS), University of Cambridge, Wilberforce Road, Cambridge, CB3 0WA, United Kingdom}

\begin{abstract}
For each \(\alpha\in[0,1)\), we say \(\alpha\) is a \emph{jump for \(r\)-graphs} if there is some contant \(\delta>0\) such that, for each \(\varepsilon>0\) and \(n\geq r\), any sufficiently large \(r\)-graph of density at least \(\alpha+\varepsilon\) contains an \(r\)-graph on \(n\) vertices with density at least \(\alpha+\delta\). Peng showed that, for \(r\leq s\), whenever \(\alpha r!/r^r\) is a non-jump for \(r\)-graphs, the density \(\alpha s!/s^s\) must be a non-jump for \(s\)-graphs. Liu and Pikhurko found an interval of non-jumps for \(r\)-graphs, for any \(r\geq 3\). Recently, a construction was given by Gu to show that \(r!/r^r\) is a non-jump for \(r\)-graphs with \(r\geq 5\). In this note, we leverage this to show that whenever \(\alpha r!/r^r\) is the Lagrangian of some \(r\)-graph, then the density \(\alpha s!/s^s\) is a non-jump for \(s\)-graphs for each \(s\geq r+5\). We thus observe that the set of \(\alpha\) such that \(\alpha r!/r^r\) is a non-jump for sufficiently large \(r\) is dense in \([1,\infty)\). Moreover, we combine this with Liu and Pikhurko's result to show that for some absolute constants \(c,C>0\) and sufficiently large \(r\), every density in \([cr!/r^r,C]\) is a non-jump for \(r\)-graphs.
\end{abstract}

\section{Introduction}

An \(r\)-\emph{uniform hypergraph}, or \(r\)-\emph{graph}, is an ordered pair \(G=(V(G),E(G))\) with \(E\subset V^{(r)}\). We will often identify an \(r\)-graph with its edge set. We say an \(r\)-graph \(G\) has \emph{order} \(\left|V\right|\), and \emph{density}
\[\frac{|E(G)|}{\left|V(G)^{(r)}\right|}.\]
We say \(\alpha \in [0,1)\) is a \emph{jump for} \(r\)-\emph{graphs} if there is some \(\delta>0\) such that for each \(\varepsilon>0\) and \(n\geq r\), any sufficiently large \(r\)-graph of density at least \(\alpha+\varepsilon\) contains an \(r\)-graph of order \(n\) and density at least \(\alpha+\delta\).

The Erd\H{o}s-Stone-Simonovits theorem \cite{erdos_structure_1946} implies that for \(2\)-graphs, every density \(\alpha\in[0,1)\) is a jump. Erd\H{o}s \cite{erdos_extremal_1971} went on to prove that for any \(r\geq 3\), every density below \(r!/r^r\) is a jump. Notice that here \(r!/r^r\) is the limit of the density of a balanced complete \(r\)-partite graph as its order increases to infinity. He conjectured that all densities in \([0,1)\) should be jumps for \(r\)-graphs, offering a thousand dollars for a proof or disproof. Frankl and R\"odl \cite{frankl_hypergraphs_1984} disproved this conjecture, finding a non-jump for \(r\)-graphs for each \(r\geq 3\).

Other non-jumps were then found, largely using similar techniques: see, for example, \cite{frankl_note_2007,gu_non-jumping_2018,liu2026number49nonjump3graphs,peng_non-jumping_2007,peng_subgraph_2007,peng_using_2007,peng_using_2008,peng_jumping_2009,peng_generating_2008,RANDALLSHAW2026104400,yan_non-jumping_2023}. Peng \cite{peng_jumping_2009} proved the following:
\begin{theorem}[\cite{peng_jumping_2009}]\label{thm:peng}
If a density \(\alpha\frac{r!}{r^r}\) is a non-jump for \(r\)-graphs, then for any \(s\geq r\), the density \(\alpha\frac{s!}{s^s}\) is also a non-jump for \(s\)-graphs.
\end{theorem}
More recently, Liu and Pikhurko \cite{liu2026intervalshypergraphturandensities} found non-degenerate intervals of non-jumps proving the following result:
\begin{theorem}\label{thm:liupikhurko}
For each \(r\geq 3\), there is some \(\delta_r>0\) such that every density in \([1-\delta_r,1)\) is a non-jump.
\end{theorem}
Their statement is actually in terms of an interval of Tur\'an densities, but this equivalent version follows from their observation that \(\alpha\) is a jump if and only if some open interval \((\alpha, \alpha + c)\) contains no Tur\'an densities.

Erd\H{o}s also made the smaller conjecture that the value \(r!/r^r\) itself should be a jump for \(r\)-graphs, offering five hundred dollars for a proof or disproof. Recently, Gu \cite{hexagon:2611.01428v1} uploaded a disproof of this for \(r\geq5\):

\begin{theorem}[\cite{hexagon:2611.01428v1}]\label{thm:gu}
    For \(r\geq 5\), the density \(\frac{r!}{r^r}\) is a non-jump.
\end{theorem}

For any \(r\)-graph \(G\), we say \(w:V(G)\to \mathbb{R}\) is a \emph{weighting of} \(G\) if, for each \(v\), the weight \(w(v)\) assigned to \(v\) is non-negative, and the total weight across all vertices is \(1\). The weight of an edge is then defined to be \(w(e)=\prod_{v\in e}w(v)\), and the weight of the whole graph is defined to be \(w(G)=\sum_{e\in E(G)}w(e)\).
The \emph{Lagrangian} of \(G\) is then
\[\lambda(G)=\max\left\{w(G): w\text{ a weighting of G}\right\}.\]
Frankl and R\"odl \cite{frankl_hypergraphs_1984} showed that \(r!\lambda(G)\) is the limit, taken as \(n\to\infty\), of the maximal density of any blow-up of \(G\) of order \(n\). Brown and Simonovits \cite{BROWN1984147} showed that the set \(\{r!\lambda(G): G\text{ an }r\text{-graph}\}\) is not just contained in the set of Tur\'an densities for \(r\)-graphs, but in fact is dense in it. Hence it follows that \(\alpha\) is a jump if and only if some open interval \((\alpha, \alpha+c)\) does not contain \(r!\lambda(G)\) for any \(r\)-graph \(G\).

Using Theorem \ref{thm:gu}, we prove the following results:
\begin{theorem}\label{thm:lagrangiansdontjump}
If some \(r\)-graph has Lagrangian \(\frac{\alpha}{r^r}\), then for all \(s\geq r+5\), the density \(\alpha \frac{s!}{s^s}\) is a non-jump for \(s\)-graphs.
\end{theorem}
\begin{theorem}\label{thm:eventualnonjumpsaredense}
Let \(S\) be the set of all \(\alpha\) such that, for sufficiently large \(r\), the density \(\alpha\frac{r!}{r^r}\) is a non-jump for \(r\)-graphs. Then \(S\) is dense in \([1,\infty)\).
\end{theorem}

Using Theorem \ref{thm:liupikhurko}, we derive our main result:

\begin{theorem}\label{thm:largeinterval}
    There exist absolute constants \(c,C>0\) such that, for all sufficiently large \(r\), every density in \(\left[cr!/r^r,C\right]\) is a non-jump for \(r\)-graphs.
\end{theorem}
We do not compute an effective bound for \(C\), but we may take \(c=\frac92\).

\section{Proof of Theorems \ref{thm:lagrangiansdontjump} and \ref{thm:eventualnonjumpsaredense}}

The proof uses a generalisation of the notion of augmenting hypergraphs, used by Peng \cite{peng_jumping_2009} to witness Theorem \ref{thm:peng}. We define an operation \(*\) that combines an $r$-graph $G$ with an $s$-graph $H$ to form an $r+s$-graph. Let $G*H$ denote the $r+s$-graph on vertex set $V(G) \sqcup V(H)$ with edge set $\{e \cup f: e \in G, f \in H\}$. We now calculate the Lagrangian of this construction.

\begin{lemma}\label{lem:star}
    Let $G$ be a $r$-graph and $H$ be a $s$-graph. Then $\lambda(G * H) = \frac{r^rs^s}{(r+s)^{r+s}}\lambda(G)\lambda(H).$
\end{lemma}
\begin{proof}
    Given a weighting $w$ of $V(G*H)$, let $w_{G}$ denote the restriction to $G$ and $w_{H}$ denote the restriction to $H$. Expanding, we find that $w(G*H) = w_{G}(G)w_{H}(H)$. Writing \(a=\sum_{v\in V(G)}w_{G}\), we observe that the function \(w'_G(v)=a^{-1}w(G)\) is a weighting of \(G\), and that \(w'_H(v)=(1-a)^{-1}w_H(v)\) is a weighting of \(H\). So now \(w(G*H)=a^r(1-a)^sw'_G(G)w'_H(H)\). But this is at most \(\frac{r^rs^s}{(r+s)^{r+s}}\lambda(G)\lambda(H)\), with equality obtained when \(a=\frac{r}{r+s}\), and \(w'_G,w'_H\) are weightings of \(G,H\) respectively obtaining \(\lambda(G),\lambda(H)\).
    
\end{proof}

\begin{proof}[Proof of Theorem 2] Let $G$ be a $r$-graph with Lagrangian $\frac{\alpha}{r^r}$. Let $H_n$ be a sequence of $5$-graphs with Lagrangians tending to $\frac{1}{5^5}$ from above---such a sequence exists by Theorem \ref{thm:gu}. Then $\lambda(G * H_n)$ tends to $\frac{\alpha}{(r+5)^{r+5}}$ from above. The conclusion now follows from Theorem \ref{thm:peng}.
\end{proof}

\begin{proof}[Proof of Theorem 3] It is sufficient to show that the densities $\alpha$ for which there exists a $r$-graph $H$ with Lagrangian equal to $\alpha/r^r$ is dense in $[1,\infty)$ by Theorem \ref{thm:lagrangiansdontjump}. To see this, notice that for any \(\delta>0\), we may find a \(5\)-graph \(H\) with Lagrangian \(5^{-5}(1+\varepsilon)\), for some \(0<\varepsilon<\delta\), by Theorem \ref{thm:gu}. Now \(H_n=H*\cdots*H\), where this expression has \(n\) copies of \(H\), has Lagrangian \((5n)^{-5n}(1+\varepsilon)^n\). But since \(\varepsilon\) was arbitarily small, and \(n\) was arbitrary, the set of possible values of \((1+\varepsilon)^n\) is dense in \([1,\infty).\)
    
\end{proof}

\section{Proof of Theorem \ref{thm:largeinterval}}

Recall that Theorem \ref{thm:liupikhurko} implies that there is some \(\delta_3>0\) such that every density in \(\left[1-\delta_3,1\right)\) is a non-jump. This implies that for every \(r\geq 3\), every density in the interval \(\left[\frac92(1-\delta_3),\frac92\right)\) is a non-jump for \(r\)-graphs.  We use this to prove the following lemma:

\begin{lemma}\label{lem:92interval}
    There is some \(r\) such that every density in the interval \(\left[\frac92\cdot\frac{r!}{r^r},9\frac{r!}{r^r}\right]\) is a non-jump for \(r\)-graphs.
\end{lemma}

\begin{proof}
    By Theorem \ref{thm:gu}, we may choose some \(5\)-graph \(H\) with Lagrangian \(5^{-5}(1+\varepsilon\) for some \(\varepsilon>0\) such that \(1+\varepsilon < \left(1-\delta_3\right)^{-1}\). Let \(s\) be the smallest integer such that \((1+\varepsilon)^s>2\). For each \(0\leq k \leq s\), we define the \((5s)\)-graph \(H_k\) to be \(H*\cdots* H * K_5^{(5)} * \cdots * K_5^{(5)}\), with \(k\) instances of \(H\) and \(s-k\) instances of \(K_5^{(5)}\) in the expression, where \(K_5^{(5)}\) is the \(5\)-graph comprising a single edge. Now by Lemma \ref{lem:star}, this has Lagrangian
    \[\lambda\left(H_k\right)=\frac{(5s)!}{(5s)^{5s}}(1+\varepsilon)^k.\]

    We now set \(r=5s+3\). By Theorem \ref{thm:liupikhurko}, the set of Lagrangians of \(3\)-graphs is dense in \(\left[\frac16\left(1-\delta_3\right),\frac16\right)\). But now notice that for any \(3\)-graph \(G\), we must have
    \[\lambda\left(G*H_k\right)=\frac{27}{r^r}(1+\varepsilon)^k.\]
    So applying this to the set \(\left[\frac16\left(1-\delta_3\right),\frac16\right)\), we find that the set of Lagrangians of \(r\)-graphs is dense in the interval
    \[I_k=\left[\frac9{2r^r}\left(1-\delta_3\right)(1+\varepsilon)^k,\frac9{2r^r}(1+\varepsilon)^k\right).\]
    But by the way we chose \(\varepsilon\) and \(s\), the intervals \(I_0,\dots,I_s\) cover \(\left[\frac9{2r^r},\frac{9}{r^r}\right]\). So the set of Lagrangians of \(r\)-graphs is dense in  \(\left[\frac9{2r^r},\frac{9}{r^r}\right]\), which gives the desired result.
\end{proof}

We will also need the following straightforward lemma:

\begin{lemma}\label{lem:binary}
    For any \(r\geq 2\), and any \(\varepsilon>0\), there exists a sequence of \(r\)-graphs \(G_0,\dots,G_\ell\) such that \(\lambda(G_0)\geq \frac{1}{r!}(1-\varepsilon)\) and \(\lambda\left(G_\ell\right)=r^{-r}\), and additionally for each \(i=0,\dots,r-1\), we have
    \[\frac12\lambda(G_i)\leq\lambda(G_{i+1})\leq \lambda(G_i).\]
\end{lemma}
\begin{proof}
    Notice that the complete \(r\)-graph on \(n\) vertices \(K_n^{(r)}\) has Lagrangian at least
    \[\frac1{n^r}{n\choose r}=\frac1{r!}-o(1)\]
    as \(n\to\infty\). Hence for some sufficiently large \(n\), this is at least \(\frac{1}{r!}(1-\varepsilon)\). Fix such an \(n\), and let \(G_0=K_{n}^{(r)}\).

    Suppose we have already chosen \(G_0,\dots,G_t\) such that each \(i<t\) has \(\frac12\lambda(G_i)\leq \lambda(G_{i+1})\leq \lambda(G_i)\), but \(\lambda(G_t)\neq r^{-r}\). Since \(r^{-r}\) is the smallest positive Lagrangian of an \(r\)-graph, we must have \(\lambda(G_t)>r^{-r}\). Since \(r^{-r}\) is the maximal weight of a single edge, any maximal weighting \(w\) of \(G_t\) must assign positive weight to at least two edges. Fix such a \(w\), and let \(e\) be the edge of \(G_t\) with the smallest positive weight assigned to it by \(w\). Certainly \(w(e)\leq \frac12 w(G_t)\). Now set \(G_{t+1}=G_t-e\), and notice that certainly \(\lambda(G_{t+1})\leq \lambda(G_t)\), as \(G_{t+1}\) is a subgraph of \(G_t\). But now
    \[\lambda(G_{t+1})\geq w(G_{t+1})=\lambda(G_t)-w(e)\geq \frac12\lambda(G_t).\]
    Hence we have
    \[\frac12\lambda(G_t)\leq\lambda(G_{t+1})\leq \lambda(G_t),\]
    as desired. But each of the \(r\)-graphs we construct has one fewer edge than the previous one, so eventually this sequence must terminate in some \(G_\ell\) with Lagrangian \(r^{-r}\).
\end{proof}

We now combine the constructions of these two lemmas using \(*\) to prove Theorem \ref{thm:largeinterval}.

\begin{proof}[Proof of Theorem \ref{thm:largeinterval}]
    Let \(r_*\) be the value of \(r\) chosen in Lemma \ref{lem:92interval}. We will prove Theorem \ref{thm:largeinterval} for any \(r\geq r_*+2\). Let \(G_0,\dots\,G_\ell\) be the sequence of \((r-r*)\)-graphs constructed by Lemma \ref{lem:binary} for some small fixed \(\varepsilon>0\). Then recall that by Lemma \ref{lem:star}, for any \(r_*\)-graph \(H\), we have
    \[\lambda(G_i*H)=\frac{r_*^{r_*}(r-r_*)^{(r-r_*)}}{r^r}\lambda(G_i)\lambda(H).\]
    Allowing \(H\) to range over the interval constructed in Lemma \ref{lem:92interval}, this shows that Lagrangians of \(r\)-graphs are dense in the interval
    \[I_i=\left[\frac92\cdot\frac{(r-r_*)^{(r-r_*)}}{r^r}\lambda(G_i),9\frac{(r-r_*)^{(r-r_*)}}{r^r}\lambda(G_i)\right].\]
    But by the construction of the \(G_i\), these intervals have union
    \[I_0\cup\cdots\cup I_\ell\supset\left[\frac9{2r^r},9\frac{1}{r^r}\frac{(r-r_*)^{(r-r_*)}}{(r-r_*)!}(1-\varepsilon)\right].\]
    Since Lagrangians of \(r\)-graphs are dense in this set, we find that every density in
    \[I=\left[\frac{9r!}{2r^r},9\frac{r!}{r^r}\frac{(r-r_*)^{(r-r_*)}}{(r-r_*)!}(1-\varepsilon)\right]\]
    is a non-jump.
    But now observe that Stirling's approximation shows that \(n!/n^n=\sqrt{2\pi n}\ e^{-n}(1+o(1))\) as \(n\to\infty\). Hence the upper limit of \(I\) is
    \[9\frac{\sqrt{r} e^{-r_*}}{\sqrt{r-r_*}}(1-\varepsilon)(1+o(1))=9e^{-r_*}(1-\varepsilon)(1+o(1))=\Theta(1)\]
    as \(r\to\infty\). Choose \(C\) such that this upper limit is at least \(C\) for sufficiently large \(r\). Then taking \(c=\frac92\), we have the desired result.
\end{proof}

\section{Acknowledgement}
The first author is funded by an Internal Graduate Studentship of Trinity College, Cambridge. The second author is funded by a Cambridge Trust scholarship.

	\bibliographystyle{plain}
\bibliography{main}

@article{frankl_hypergraphs_1984,
	title = {Hypergraphs do not jump},
	volume = {4},
	issn = {1439-6912},
	url = {https://doi.org/10.1007/BF02579215},
	doi = {10.1007/BF02579215},
	language = {en},
	number = {2},
	urldate = {2024-04-06},
	journal = {Combinatorica},
	author = {Frankl, P. and Rödl, V.},
	year = {1984},
	pages = {149--159},
}

@article{peng_jumping_2009,
	title = {On {Jumping} {Densities} of {Hypergraphs}},
	volume = {25},
	issn = {1435-5914},
	url = {https://doi.org/10.1007/s00373-010-0874-4},
	doi = {10.1007/s00373-010-0874-4},
	language = {en},
	number = {5},
	urldate = {2024-04-06},
	journal = {Graphs and Combinatorics},
	author = {Peng, Y.},
	year = {2009},
	pages = {759--766},
}

@article{erdos_structure_1946,
	title = {On the structure of linear graphs},
	volume = {52},
	issn = {0002-9904, 1936-881X},
	url = {https://www.ams.org/bull/1946-52-12/S0002-9904-1946-08715-7/},
	doi = {10.1090/S0002-9904-1946-08715-7},
	language = {en},
	number = {12},
	urldate = {2024-04-20},
	journal = {Bulletin of the American Mathematical Society},
	author = {Erdös, P. and Stone, A. H.},
	year = {1946},
	pages = {1087--1091},
}

@article{erdos_extremal_1971,
	title = {On some extremal problems on \textit{r}-graphs},
	volume = {1},
	issn = {0012-365X},
	url = {https://www.sciencedirect.com/science/article/pii/0012365X71900021},
	doi = {10.1016/0012-365X(71)90002-1},
	number = {1},
	urldate = {2024-04-21},
	journal = {Discrete Mathematics},
	author = {Erdös, P.},
	year = {1971},
	pages = {1--6},
}

@article{frankl_note_2007,
	title = {A note on the jumping constant conjecture of {Erdős}},
	volume = {97},
	issn = {0095-8956},
	url = {https://www.sciencedirect.com/science/article/pii/S0095895606000670},
	doi = {10.1016/j.jctb.2006.05.004},
	number = {2},
	urldate = {2024-04-21},
	journal = {Journal of Combinatorial Theory, Series B},
	author = {Frankl, P. and Peng, Y. and Rödl, V. and Talbot, J.},
	year = {2007},
	pages = {204--216},
}

@article{gu_non-jumping_2018,
	title = {Non-jumping numbers for 5-uniform hypergraphs},
	volume = {317},
	issn = {0096-3003},
	url = {https://www.sciencedirect.com/science/article/pii/S0096300317305659},
	doi = {10.1016/j.amc.2017.08.014},
	urldate = {2024-04-22},
	journal = {Applied Mathematics and Computation},
	author = {Gu, R. and Li, X. and Qin, Z. and Shi, Y. and Yang, K.},
	year = {2018},
	pages = {234--251},
}

@article{yan_non-jumping_2023,
	title = {Non-jumping {Turán} densities of hypergraphs},
	volume = {346},
	issn = {0012-365X},
	url = {https://www.sciencedirect.com/science/article/pii/S0012365X22004010},
	doi = {10.1016/j.disc.2022.113195},
	number = {1},
	urldate = {2025-04-04},
	journal = {Discrete Mathematics},
	author = {Yan, Z. and Peng, Y.},
	year = {2023},
	pages = {113195},
}

@article{peng_non-jumping_2007,
	title = {Non-{Jumping} {Numbers} for 4-{Uniform} {Hypergraphs}},
	volume = {23},
	issn = {1435-5914},
	url = {https://doi.org/10.1007/s00373-006-0689-5},
	doi = {10.1007/s00373-006-0689-5},
	language = {en},
	number = {1},
	urldate = {2025-05-16},
	journal = {Graphs and Combinatorics},
	author = {Peng, Y.},
	year = {2007},
	pages = {97--110},
}

@article{peng_using_2007,
	title = {Using {Lagrangians} of hypergraphs to find non-jumping numbers({II})},
	volume = {307},
	issn = {0012-365X},
	url = {https://www.sciencedirect.com/science/article/pii/S0012365X0600690X},
	doi = {10.1016/j.disc.2006.09.024},
	number = {14},
	urldate = {2025-05-16},
	journal = {Discrete Mathematics},
	author = {Peng, Y.},
	year = {2007},
	pages = {1754--1766},
}

@article{peng_using_2008,
	title = {Using {Lagrangians} of {Hypergraphs} to {Find} {Non}-{Jumping} {Numbers} ({I})},
	volume = {12},
	issn = {0219-3094},
	url = {https://doi.org/10.1007/s00026-008-0353-2},
	doi = {10.1007/s00026-008-0353-2},
	language = {en},
	number = {3},
	urldate = {2025-05-16},
	journal = {Annals of Combinatorics},
	author = {Peng, Y.},
	year = {2008},
	pages = {307--324},
}

@article{peng_generating_2008,
	title = {Generating non-jumping numbers recursively},
	volume = {156},
	issn = {0166-218X},
	url = {https://www.sciencedirect.com/science/article/pii/S0166218X07003976},
	doi = {10.1016/j.dam.2007.09.003},
	number = {10},
	urldate = {2025-05-16},
	journal = {Discrete Applied Mathematics},
	author = {Peng, Y. and Zhao, C.},
	year = {2008},
	pages = {1856--1864},
}

@article{peng_subgraph_2007,
	title = {Subgraph densities in hypergraphs},
	volume = {27},
	issn = {2083-5892},
	url = {https://eudml-prod.vls.icm.edu.pl/doc/270519},
	language = {eng},
	number = {2},
	urldate = {2025-05-16},
	journal = {Discussiones Mathematicae Graph Theory},
	author = {Peng, Y.},
	year = {2007},
	pages = {281--297},
}

@article{RANDALLSHAW2026104400,
title = {Minimal hypergraph non-jumps},
journal = {European Journal of Combinatorics},
volume = {137},
pages = {104400},
year = {2026},
issn = {0195-6698},
doi = {https://doi.org/10.1016/j.ejc.2026.104400},
url = {https://www.sciencedirect.com/science/article/pii/S0195669826000685},
author = {Benedict {Randall Shaw}}
}

@article{liu2026number49nonjump3graphs,
      title={The number $4/9$ is a non-jump for $3$-graphs}, 
      author={Xizhi Liu and Dhruv Mubayi},
      year={2026},
      eprint={2605.13567},
      archivePrefix={arXiv},
      primaryClass={math.CO},
      url={https://arxiv.org/abs/2605.13567}, 
      journal={arXiv preprint arXiv:2605.13567},
}

@article{liu2026intervalshypergraphturandensities,
      title={Intervals of hypergraph {Tur\'an} densities}, 
      author={Xizhi Liu and Oleg Pikhurko},
      year={2026},
      eprint={2605.25914},
      archivePrefix={arXiv},
      primaryClass={math.CO},
      url={https://arxiv.org/abs/2605.25914}, 
      journal={arXiv preprint arXiv:2605.25914},
}

@article{BROWN1984147,
title = {Digraph extremal problems, hypergraph extremal problems, and the densities of graph structures},
journal = {Discrete Mathematics},
volume = {48},
number = {2},
pages = {147-162},
year = {1984},
issn = {0012-365X},
doi = {https://doi.org/10.1016/0012-365X(84)90178-X},
url = {https://www.sciencedirect.com/science/article/pii/0012365X8490178X},
author = {W.G Brown and M Simonovits}
}

@article{hexagon:2611.01428v1,
  title={Counterexamples to {Erdős} {Problem} 1075},
  key={hexagon:2611.01428v1},
  howpublished={Hexagon preprint hexagon:2611.01428v1},
  year={2026},
  note={Contributors: Qiyuan Gu},
  url={https://hexagonmath.org/2611.01428v1}
}

\end{document}